\documentclass{amsart}
\usepackage{amsmath,amsfonts,amssymb}
\usepackage{graphicx}

\newtheorem{theorem}{Theorem}[section]
\newtheorem{lemma}[theorem]{Lemma}

\theoremstyle{definition}

\theoremstyle{remark}
\newtheorem{remark}[theorem]{Remark}

\numberwithin{equation}{section}

\begin{document}

\title[The Finite Hardy Constant in $\ell_p$]{Two-Sided Estimates for the Best Constant in the Finite Hardy Inequality in $\ell_p$}

\author[Ivan Gadjev]{Ivan Gadjev}
\address{Department of Mathematics and Informatics,
University of Sofia,
5 James Bourchier Blvd., 
1164 Sofia, Bulgaria}
\email{gadjev@fmi.uni-sofia.bg}

\subjclass[2020]{Primary 26D10, 26D15}
      
\keywords{Hardy inequality, finite sections, sharp constant, almost extremal sequence.}  

\begin{abstract}
We study the best constant $d_n=d_n(p)$ in the finite discrete Hardy
inequality
\[
\sum_{k=1}^{n}\Big(\frac{1}{k}\sum_{j=1}^{k}a_j\Big)^p\leq d_n\sum_{k=1}^{n}a_k^p,
\qquad a_k\geq0 .
\]
Let $q=p/(p-1)$. For every $p>1$ we construct an explicit sequence showing
that $d_n(p)\geq q^p-c_1(p)/\ln^2n$ for all $n\geq2$, and we prove the
matching upper estimate $d_n(p)\leq q^p-c_2(p)/\ln^2n$ for all $n\geq2$ by
a refined factorization argument. In particular,
$q^p-d_n(p)\asymp_p(\ln n)^{-2}$ uniformly in $n\geq2$, for every $p>1$.
\end{abstract}

\maketitle

\section{Introduction and statement of the results}

Between 1919 and 1925, in the series of papers \cite{H1919, H1920, H1925}, G.~H.~Hardy proved the celebrated integral and discrete Hardy inequalities. For $p>1$, the integral inequality states that 
\[
\int_0^\infty\left(\frac{1}{x}\int_0^xf(t)\,dt\right)^p\,dx\leq
\left(\frac{p}{p-1}\right)^{p}\,\int_0^\infty f^p(x)\,dx
\]
holds for every non-negative measurable function $f$ such that $f^p$ is integrable over $(0,\infty)$. 

The corresponding discrete version claims that 
\begin{equation}\label{eq02}
\sum_{k=1}^{\infty}\Big(\frac{1}{k}\sum_{j=1}^{k}a_j\Big)^p\leq
\left(\frac{p}{p-1}\right)^{p}\,\sum_{k=1}^{\infty}{a_k^p}
\end{equation}
for every sequence $\{ a_k \}$ of non-negative numbers for which the series on the right-hand side converges. 

In his 1920 paper \cite{H1920}, Hardy noted that he and Marcel Riesz derived \eqref{eq02} independently, though with the larger constant $(p^2/(p-1))^p$. E.~Landau, in a letter \cite{Lan2} dated 1921 and published later in \cite{Lan1}, was the first to obtain \eqref{eq02} with the sharp constant $(p/(p-1))^{p}$. Specifically, testing \eqref{eq02} with $a_k^\ast=k^{-1/p-\varepsilon}$ and letting $\varepsilon \to 0^+$, Landau confirmed the optimality of $(p/(p-1))^{p}$ and observed that equality in \eqref{eq02} occurs only for the trivial sequence $a_k=0$ ($k \in \mathbb{N}$).

The lack of nontrivial extremizers and the failure of Landau's asymptotic argument for finite sequences motivate the study of the finite discrete Hardy inequality:
\begin{equation}\label{eqI16}
\sum_{k=1}^{n}\Big(\frac{1}{k}\sum_{j=1}^{k}a_j\Big)^p\leq
d_n\,\sum_{k=1}^n{a_k^p},
\end{equation}
where $d_n = d_n(p)$ denotes the smallest constant for which \eqref{eqI16} holds for all non-negative $n$-tuples $\{a_k\}_{k=1}^n$. Our main goal is to establish quantitative estimates for \(d_n(p)\) and to construct explicit almost extremal sequences, motivated by the fundamental role of Hardy's inequalities and their generalizations, such as weighted Hardy and Hardy--Sobolev inequalities \cite{KP2003}.

For $p=2$, the behavior of $d_n$ has been studied extensively \cite{HW1, HW2, Wilf, Wilf2, Pec}. In \cite{Wilf}, H.~S.~Wilf determined the exact rate of convergence:
\[
d_n=4-\frac{16\pi^2}{\ln^2n}+O\left(\frac{\ln\ln n}{\ln^3n} \right),
\]
which was refined by F.~\v{S}tampach \cite{FS} to
\[
d_n=4-\frac{16\pi^2}{\ln^2n}+\frac{32\pi^2(\gamma+6\ln 2)}{\ln^3n}+O\left(\frac{1}{\ln^4n} \right).
\]
In \cite{DIGR}, using a characterization in terms of the smallest zero of a continuous dual Hahn polynomial \cite{Long}, it was shown that for every integer $n \ge 3$,
\begin{equation}\label{eq022}
4\Bigg(1-\frac{4}{\ln n +4}\Bigg)\leq d_n \leq 4\Bigg(1-\frac{8}{(\ln n + 4)^2}\Bigg).
\end{equation}
In \cite{DGM, GG}, we avoided Hilbert space spectral methods and constructed an explicit almost extremal sequence for $p=2$:

\begin{theorem}[\cite{DGM}]\label{th02}
Let
\begin{equation}\label{eq028}
a_k=\int_k^{k+1}h(x)\,dx,
\end{equation}
where 
\[
h(x)=x^{-1/2}\left(2\alpha\cos(\alpha\ln x)+\sin(\alpha\ln x) \right),\quad 1\le x\le n+1,
\]
and $\alpha$ is the unique solution of $\tan(\alpha\ln (n+1))+2\alpha=0$ in $\left(\frac{\pi}{2\ln(n+1)},\frac{\pi}{\ln(n+1)} \right)$. Then 
\begin{equation}\label{eq018}
\sum_{k=1}^{n}\Big(\frac{1}{k}\sum_{j=1}^{k}a_j\Big)^2\geq \frac{4}{1+4\alpha^2}\,\sum_{k=1}^{n}{a_k^2}.
\end{equation}
\end{theorem}

Throughout the paper, $q=p/(p-1)$ denotes the conjugate exponent of $p$.
For general $p>1$, the asymptotic behaviour of $d_n$ goes back to
Ackermans \cite{Ack}, who, extending de~Bruijn's method for Carleman's
inequality, proved that
$d_n^{1/p}=q-2\pi^2q^2/(p\ln^2n)+O(\ln^{-3}n)$, that is,
\begin{equation}\label{eq:Ackermans}
d_n=q^p\left(1-\frac{2\pi^2q}{\ln^2n}\right)+O\big(\ln^{-3}n\big),
\qquad n\to\infty
\end{equation}
(see also \cite{WilfBook} and, for weighted versions with $p\geq2$,
\cite{Gao}). Recently, Huang \cite{Huang} characterised the extremal
vector implicitly, through an exact shooting family, and obtained a full
asymptotic expansion of $d_n$ in powers of $(\ln n+\kappa(p))^{-1}$. These
results are asymptotic, and the extremal sequences are described only
implicitly. Two-sided estimates of the form
$q^p-c_1(p)/\ln^2n\leq d_n\leq q^p-c_2(p)/\ln^2n$ for $p\geq2$, with an
explicit almost extremal sequence, were stated in
\cite[Theorem~1.6]{IG23}. The present paper contains complete proofs of
these estimates, in a revised form, and extends them to $1<p<2$.

In this paper we give non-asymptotic estimates, valid for every $n\geq2$
and every $p>1$, together with an explicit almost extremal sequence. Our
main result establishes the exact order $(\ln n)^{-2}$ of the deficit
$q^p-d_n(p)$, uniformly in $n\geq2$. The lower estimate rests on a
comparison between the discrete and the continuous Hardy quotients
(Lemma~\ref{lem:comparison}); the upper estimate follows from a refined
factorization argument.

\begin{theorem}\label{th2}
Let $p>1$. Then the following assertions hold.

\begin{enumerate}

\item[\textnormal{(i)}]
There exist positive constants $c_1(p)$ and $c_2(p)$, depending only on
$p$, such that for every integer $n\geq2$,
\begin{equation}\label{MR2}
q^p-\frac{c_1(p)}{\ln^2 n}
\leq d_n(p)\leq
q^p-\frac{c_2(p)}{\ln^2 n}.
\end{equation}

\item[\textnormal{(ii)}]
The lower estimate in \eqref{MR2} is obtained by testing \eqref{eqI16} with the explicit sequence
\[
a_k^*=\int_k^{k+1}f^*(x)\,dx,
\qquad k=1,\ldots,n,
\]
where
\begin{equation}\label{eq20}
f^*(x)=\frac{1}{x^{1/p}}
\left(\alpha q\cos(\alpha\ln x)+\sin(\alpha\ln x)\right),
\qquad 1\leq x\leq n+1,
\end{equation}
and $\alpha$ is the unique solution of $\tan(\alpha\ln(n+1))+\alpha q=0$
in the interval $\big(\frac{\pi}{2\ln(n+1)},\frac{\pi}{\ln(n+1)}\big)$;
that is,
\begin{equation}\label{eqR1}
\sum_{k=1}^{n}
\left(\frac{1}{k}\sum_{j=1}^{k}a_j^*\right)^p
\geq
\left(q^p-\frac{c_1(p)}{\ln^2 n}\right)
\sum_{k=1}^{n}(a_k^*)^p.
\end{equation}

\end{enumerate}
\end{theorem}

\begin{remark}
Asymptotically, the order $(\ln n)^{-2}$ also follows from
\eqref{eq:Ackermans}, which gives
$\ln^2n\,\bigl(q^p-d_n(p)\bigr)\to2\pi^2q^{p+1}$; the constants $c_1(p)$ and
$c_2(p)$ in \eqref{MR2} are not claimed to be optimal. For $p=2$, explicit
two-sided estimates are given by \eqref{eq022}. The proof of the upper
estimate in \eqref{MR2} uses the same weights for all $p>1$, but the
auxiliary inequalities differ for $p>2$ and $1<p\leq2$.
\end{remark}

Henceforth, $c=c(p)$, $C(p)$, $c_1(p),c_2(p),\dots$ denote positive constants depending only on $p$, whose values may vary from line to line, and $O(F)$ denotes a quantity whose absolute value is at most $C(p)|F|$, with $C(p)$ independent of $n$, of the summation indices and of the constant $A$ introduced in Section~4.

The paper is organized as follows. Section 2 contains a comparison lemma between the discrete and the continuous Hardy quotients and the auxiliary inequalities for the upper estimate. Section 3 proves the lower estimate in \eqref{MR2} and assertion (ii) of Theorem~\ref{th2}, and Section 4 proves the upper estimate in \eqref{MR2}, first for $p>2$ and then for $1<p\leq2$.

\section{Auxiliary results}

We first record the comparison between the discrete and the continuous
Hardy quotients, which is used in the proof of the lower estimate.

\begin{lemma}\label{lem:comparison}
Let $p>1$ and $n\geq1$. If $f\geq0$, $f\in L^p(1,n+1)$, $f\not\equiv0$,
and $a_k=\int_k^{k+1}f(t)\,dt$, then
\[
\frac{\sum_{k=1}^n\big(\frac1k\sum_{j=1}^ka_j\big)^p}{\sum_{k=1}^na_k^p}
\geq
\frac{\int_1^{n+1}\big(\frac1x\int_1^xf(t)\,dt\big)^pdx}{\int_1^{n+1}f^p(x)\,dx}.
\]
\end{lemma}

\begin{proof}
Put $F(x)=\int_1^xf(t)\,dt$, which is non-decreasing. Then
$\sum_{j=1}^ka_j=F(k+1)$, and for $x\in[k,k+1]$ we have $F(x)\leq F(k+1)$
and $1/x\leq1/k$. Hence
\[
\int_1^{n+1}\left(\frac{F(x)}x\right)^pdx
=\sum_{k=1}^n\int_k^{k+1}\left(\frac{F(x)}x\right)^pdx
\leq\sum_{k=1}^n\left(\frac{F(k+1)}k\right)^p .
\]
By Jensen's inequality on intervals of length one,
$a_k^p\leq\int_k^{k+1}f^p$, so $\sum_ka_k^p\leq\int_1^{n+1}f^p$.
\end{proof}

The remaining lemmas are used only in the proof of the upper estimate.
Lemmas~\ref{lem_telescope}, \ref{lem_diff_bound}, \ref{lem_pos_i2},
\ref{lem_pos_i1} and~\ref{lem_L2_i2} are used for $p>2$,
Lemmas~\ref{lem_telescope_small}, \ref{lem_L2_small} and~\ref{lem_pos_small}
for $1<p\leq2$, and the others for every $p>1$.

\begin{lemma}\label{lem02}
For $x\geq -1$ and $0\le \alpha\le 1$, we have
\begin{equation}\label{eq2}
(1+x)^\alpha \le 1+\alpha x.
\end{equation}
\end{lemma}
\begin{proof}
See \cite[Lemma~2.2]{IG23}; it is Bernoulli's inequality with exponent $1/\alpha\geq1$.
\end{proof}

\begin{lemma}\label{lem_telescope}
For $p>2$, $\frac{1}{p}+\frac{1}{q}=1$, and any natural numbers $i$ and $n$ such that $i\le n$, the following inequality holds:
\begin{equation}\label{eq5}
\sum_{k=i}^{n}\frac{1}{k^{1+1/q}}\left(1-\frac{1}{pk^{1/q}}\right)^{p/q}
\le q\left(\frac{1}{i^{1/q}}-\frac{1}{(n+1)^{1/q}} \right).
\end{equation}
\end{lemma}
\begin{proof}
We prove that for every $k\geq1$
\begin{equation}\label{eq51}
\frac{1}{k^{1+1/q}}\left(1-\frac{1}{pk^{1/q}}\right)^{p/q}
\le q\left(\frac{1}{k^{1/q}}-\frac{1}{(k+1)^{1/q}} \right);
\end{equation}
summing \eqref{eq51} from $k=i$ to $n$ gives \eqref{eq5}. After
multiplication by $k^{1/q}/q$, \eqref{eq51} becomes
\[
\frac{1}{qk}\left(1-\frac{1}{pk^{1/q}}\right)^{p/q}+\left(\frac{k}{k+1}\right)^{1/q}\le 1 .
\]
By \eqref{eq2}, $\left(\frac{k}{k+1}\right)^{1/q}=\left(1-\frac{1}{k+1}\right)^{1/q}\le 1-\frac{1}{q(k+1)}$, so it suffices to prove that
\begin{equation}\label{eq52}
\left(1-\frac{1}{pk^{1/q}}\right)^{p/q}\le \frac{k}{k+1}.
\end{equation}
For $\beta\geq0$ and $0\leq x<1$, convexity of $x\mapsto(1-x)^{-\beta}$ gives
$(1-x)^{-\beta}\geq1+\beta x$, and hence
\[
(1-x)^{1+\beta}\leq\frac{1-x}{1+\beta x}=1-\frac{(1+\beta)x}{1+\beta x}.
\]
With $\beta=p/q-1=p-2>0$ and $x=1/(pk^{1/q})$ this yields
\[
\left(1-\frac{1}{pk^{1/q}}\right)^{p/q}\le 1-\frac{p}{pqk^{1/q}+p-q}.
\]
Therefore \eqref{eq52} follows from
$\frac{1}{k+1}\le \frac{p}{pqk^{1/q}+p-q}$, which is equivalent to
$k^{1/q}\le \frac{k}{q}+\frac{1}{p}$, an immediate consequence of Young's
inequality. The proof is complete.
\end{proof}

\begin{lemma}\label{lem_telescope_small}
For $1<p\leq2$, $\frac{1}{p}+\frac{1}{q}=1$, and any natural numbers $i$ and $n$ such that $i\le n$, the following inequality holds:
\begin{equation}\label{eq5s}
\sum_{k=i}^{n}\frac{1}{k^{1+1/q}}\left(1-\frac{1}{pk^{1/q}}\right)^{p/q}
\le \frac{q}{i^{1/q}}-\frac{q^{2-p}}{(n+1)^{1/q}}.
\end{equation}
\end{lemma}
\begin{proof}
Note that $p/q=p-1$. Put $t(x)=x^{-1-1/q}\big(1-x^{-1/q}/p\big)^{p-1}$ for
$x\geq1$, $\varphi=\ln t$ and $y=y(x)=x^{-1/q}/p\in(0,1/p]$. Then
\[
\varphi'(x)=-\frac{B(x)}{x},\qquad
B=1+\frac1q-\frac{p-1}{q}\,\frac{y}{1-y}.
\]
Since $y/(1-y)\leq1/(p-1)$, we have $1\leq B\leq1+1/q$, so $t$ is
decreasing. Moreover, $y/(1-y)^2\leq q^2/p$, and therefore
\[
x^2\big(\varphi''+\varphi'^2\big)=B+B^2-\frac{p-1}{q^2}\,\frac{y}{(1-y)^2}
\geq2-\frac{p-1}{p}>0 ,
\]
so $t$ is convex on $[1,\infty)$. The substitution $w=x^{-1/q}$ gives, for
$c\geq1$,
\begin{equation}\label{eq:int-t}
\int_c^\infty t(x)\,dx=q\int_0^{c^{-1/q}}\Big(1-\frac wp\Big)^{p-1}dw
=q\left[1-\Big(1-\frac{c^{-1/q}}{p}\Big)^{p}\right].
\end{equation}

\emph{Step 1: $\sum_{k\geq i}t(k)\leq qi^{-1/q}$ for every $i\geq1$.}
By convexity, $t(k)\leq\int_{k-1/2}^{k+1/2}t(x)\,dx$ for $k\geq2$, so
$\sum_{k\geq i}t(k)\leq\int_{i-1/2}^\infty t(x)\,dx$ for $i\geq2$. Since
$1<p\leq2$, the function $h(z)=(1-z)^p-1+pz-\frac{p(p-1)}2z^2$ satisfies
$h(0)=h'(0)=0$ and $h''(z)=p(p-1)\big[(1-z)^{p-2}-1\big]\geq0$ on
$[0,1)$; hence $(1-z)^p\geq1-pz+\frac{p(p-1)}2z^2$. With
$u=(i-\frac12)^{-1/q}$ and $z=u/p$, \eqref{eq:int-t} gives
\[
\sum_{k\geq i}t(k)\leq q\Big(u-\frac{u^2}{2q}\Big)=qu-\frac{u^2}2 .
\]
On the other hand, since $i-\frac12\geq1$,
\[
q\big(u-i^{-1/q}\big)=\int_{i-1/2}^{i}\frac{dx}{x^{1+1/q}}
\leq\frac{1}{2(i-\frac12)^{1+1/q}}\leq\frac{1}{2(i-\frac12)^{2/q}}=\frac{u^2}{2},
\]
and Step~1 follows for $i\geq2$. For $i=1$, we use the bound just proved
for the sum over $k\geq2$ in the form $\int_{3/2}^\infty t$ and
\eqref{eq:int-t}:
\[
\sum_{k\geq1}t(k)\leq t(1)+q-q\Big(1-\frac{(2/3)^{1/q}}{p}\Big)^{p}
\leq q^{1-p}+q-q\Big(1-\frac1p\Big)^{p}=q,
\]
because $t(1)=(1-1/p)^{p-1}=q^{1-p}$ and $q(1-1/p)^p=q^{1-p}$.

\emph{Step 2.} Since $t$ is decreasing and $(1-y)^{p-1}\geq(1-1/p)^{p-1}=q^{1-p}$,
\[
\sum_{k\geq n+1}t(k)\geq\int_{n+1}^\infty t(x)\,dx
\geq q^{1-p}\int_{n+1}^\infty\frac{dx}{x^{1+1/q}}=\frac{q^{2-p}}{(n+1)^{1/q}} .
\]
Subtracting this from Step~1 gives \eqref{eq5s}.
\end{proof}

\begin{lemma}\label{lem_euler_lower}
For $p>1$, $\frac{1}{p}+\frac{1}{q}=1$, and any natural numbers $i$ and $n$ such that $i\le n$, the following inequality holds:
\begin{align}\label{eq6}
\sum_{k=i}^{n}&\frac{\ln^2k-2q\ln k+2q^2}{k^{1+1/q}}\notag\\
&>\frac{q\left(\ln^2i+2q^2 \right)}{i^{1/q}}
+\frac{\ln^2i-2q\ln i+2q^2}{2i^{1+1/q}}-\frac{q\left(\ln^2n+2q^2 \right)}{n^{1/q}}.
\end{align}
\end{lemma}
\begin{proof}
This is \cite[Lemma~2.9]{IG23}, stated there for $p\geq2$; the proof is the
same for every $p>1$ (the discriminants of the quadratic polynomials in
$\ln x$ that determine the signs of $f'$ and $f''$ are negative for every
$q>1$).
\end{proof}

\begin{lemma}\label{lem_euler_upper}
For $p>2$, $\frac{1}{p}+\frac{1}{q}=1$, and any natural numbers $i$ and $n$ such that $i\le n$, the following inequality holds:
\begin{equation}\label{eq7}
\sum_{k=i}^{n}\frac{\ln^2k-2q\ln k+2q^2}{k^{1+2/q}}
<\frac{\ln^2i-2q\ln i+2q^2}{i^{1+2/q}}
+\frac{q\left(\ln^2i-q\ln i+\frac{3}{2}q^2\right)}{2i^{2/q}}.
\end{equation}
\end{lemma}	
\begin{proof}
See \cite[Lemma~2.10]{IG23}.
\end{proof}

\begin{lemma}\label{lem_diff_bound}
For $p>2$, $\frac{1}{p}+\frac{1}{q}=1$, and any natural numbers $i$ and $n$ such that $i\le n$, the following inequality holds:
\begin{align}\label{eq9}
\sum_{k=i}^n\frac{1}{k^p} &\left[\left(k^{1/q} \right)^{p/q-1}-\left(k^{1/q}-\frac{1}{p} \right)^{p/q-1} \right]
\left[k^{1/q}\left(\ln^2k-2q\ln k+2q^2 \right)-2q^2 \right]\notag\\
&<\frac{\ln^2i-2q\ln i+2q^2}{qi^{1+2/q}}+\frac{\ln^2i-q\ln i+\frac{3}{2}q^2}{2i^{2/q}}
-\frac{2q^2}{3i^{3/q}}+\frac{2q^2}{3n^{3/q}}.
\end{align}
\end{lemma}	
\begin{proof}
Since $p>2$, we have $p/q - 1 = p - 2 > 0$ and $p/q > 1$. Thus,
\[
\left(1-\frac{1}{pk^{1/q}}\right)^{p/q-1}\ge \left(1-\frac{1}{pk^{1/q}}\right)^{p/q}>1-\frac{1}{qk^{1/q}},
\]
so we obtain
\begin{align*}
\left(k^{1/q} \right)^{p/q-1}-\left(k^{1/q}-\frac{1}{p} \right)^{p/q-1}
&=\left(k^{1/q} \right)^{p/q-1}\left[1-\left(1-\frac{1}{pk^{1/q}} \right)^{p/q-1} \right]\\
&<\frac{1}{q}\left(k^{1/q} \right)^{p/q-2}.
\end{align*}
Note also that $k^{1/q}(\ln^2 k - 2q\ln k + 2q^2) - 2q^2 \ge 0$ for all $k \ge 1$. Hence,
\begin{align*}
\sum_{k=i}^n\frac{1}{k^p}& \left[\left(k^{1/q} \right)^{p/q-1}-\left(k^{1/q}-\frac{1}{p} \right)^{p/q-1} \right]
\left[k^{1/q}\left(\ln^2k-2q\ln k+2q^2 \right)-2q^2 \right]\\
&<\frac{1}{q}\sum_{k=i}^n\frac{1}{k^{1+3/q}}\left[k^{1/q}\left(\ln^2k-2q\ln k+2q^2 \right)-2q^2 \right]\\
&=\frac{1}{q}\sum_{k=i}^n\frac{\ln^2k-2q\ln k+2q^2}{k^{1+2/q}}
-2q\sum_{k=i}^n\frac{1}{k^{1+3/q}}\\
&<\frac{1}{q}\sum_{k=i}^n\frac{\ln^2k-2q\ln k+2q^2}{k^{1+2/q}}
-2q\int_{i}^n\frac{dx}{x^{1+3/q}}\\
&=\frac{1}{q}\sum_{k=i}^n\frac{\ln^2k-2q\ln k+2q^2}{k^{1+2/q}}
-\frac{2q^2}{3i^{3/q}}+\frac{2q^2}{3n^{3/q}},
\end{align*}
and the lemma follows from \eqref{eq7}.
\end{proof}

\begin{lemma}\label{lem_pos_i2}
For $p>2$ and $\frac{1}{p}+\frac{1}{q}=1$, there exists a constant $c=c(p)>0$, depending only on $p$, such that for every natural number $i\geq 2$, the following inequality holds:
\begin{equation}\label{eq10}
2q^2-\frac{3}{4}+\frac{2q}{3i^{2/q}}-\frac{2q}{i^{1+1/q}}-\frac{q^2}{i^{1/q}}
-\frac{\ln^2i-q\ln i+\frac{3}{2}q^2}{2qi^{1/q}}>c(p).
\end{equation}
\end{lemma}	
\begin{proof}
Denote the left-hand side of \eqref{eq10} by $E(i)$. As $i\to\infty$,
$E(i)\to2q^2-\frac34>0$. Hence it suffices to prove that $E(i)>0$ for
every $i\geq2$; then $c(p)=\inf_{i\geq2}E(i)>0$. For $i\geq2$ we have
\begin{align*}
&2q^2-\frac{3}{4}+\frac{2q}{3i^{2/q}}-\frac{2q}{i^{1+1/q}}-\frac{q^2}{i^{1/q}}
-\frac{\ln^2i-q\ln i+\frac{3}{2}q^2}{2qi^{1/q}}\\
&>2q^2-\frac{3}{4}-\frac{4q}{3i^{1+1/q}}-\frac{q^2}{i^{1/q}}
-\frac{\left(\ln i-q/2\right)^2+\frac{5}{4}q^2}{2qi^{1/q}}\\
&=\frac{1}{i^{1/q}}\left[ \left(2q^2-\frac{3}{4}\right)i^{1/q}-\frac{4q}{3i}-q^2
-\frac{\left(\ln i-q/2\right)^2+\frac{5}{4}q^2}{2q}\right].
\end{align*}
We will prove that for every $i\ge 2$,
\begin{align*}
\left(2q^2-\frac{3}{4}\right)i^{1/q}>q^2+\frac{4q}{3i}
+\frac{\left(\ln i-q/2\right)^2+\frac{5}{4}q^2}{2q}.
\end{align*}
We consider the cases $i=2$ and $i\geq 3$ separately.\\
\textbf{Case 1.} $i=2$.\	
We need to prove that
\begin{align*}
\left(2q^2-\frac{3}{4}\right)2^{1/q}>q^2+\frac{2}{3}q
+\frac{\left(\ln 2-q/2\right)^2+\frac{5}{4}q^2}{2q}.
\end{align*}
Since $1<q\le 2$ and $\left(\ln 2-q/2\right)^2<0.1$, it suffices to prove
\begin{align*}
\left(2q^2-\frac{3}{4}\right)2^{1/q}>q^2+\frac{2}{3}q+\frac{1}{20q}+\frac{5}{8}q
=q^2+\frac{31}{24}q+\frac{1}{20q}.
\end{align*}
Considering the function
\(f(x)=\left(2x^{2}-\frac{3}{4}\right)2^{1/x}-x^{2}-\frac{31}{24}x-\frac{1}{20x},\quad 1\le x\le 2,\)
we have
\begin{align*}
f'(x)&=4x2^{1/x}-\left(2-\frac{3}{4x^2} \right)2^{1/x}\ln 2-2x-\frac{31}{24}+\frac{1}{20x^2}\\
&>4x2^{1/x}-\frac{7}{10}\left(2-\frac{3}{4x^2} \right)2^{1/x}-2x-\frac{31}{24}\\
&=\left(4x-\frac{7}{5}+\frac{21}{40x^2} \right)2^{1/x}-2x-\frac{31}{24}\\
&>4\sqrt{2}x-\frac{7\sqrt{2}}{5}-2x-\frac{31}{24}> 4\sqrt{2}-\frac{7\sqrt{2}}{5}-2-\frac{31}{24}>0.
\end{align*}
Consequently, $f(x)$ is increasing on $[1,2]$ and $f(q)>f(1)>0$.\\
\textbf{Case 2.} $i\geq 3$.\\
We have
\[
i^{1/q}=e^{(\ln i)/q}>1+\frac{\ln i}{q}+\frac{\ln ^{2}i}{2q^{2}}\quad \text{and}\quad \left(\ln i-q/2\right)^{2}<\ln ^{2}i,
\]
so it is enough to prove that for $i\geq 3$,
\[
\left(2q^{2}-\frac{3}{4}\right)\left(1+\frac{\ln i}{q}+\frac{\ln ^{2}i}{2q^{2}}\right)>q^{2}+\frac{4q}{3i}+\frac{\ln ^{2}i}{2q}+\frac{5}{8}q.
\]
Since $\frac{2q^2-\frac{3}{4}}{2q^2}>\frac{1}{2q}$ for $q>1$, this reduces to
\(q^{2}-\frac{3}{4}+\left(2q-\frac{3}{4q}\right)\ln i>\frac{4q}{3i}+\frac{5}{8}q.\)
Using $2q-\frac{3}{4q}>\frac{5}{4}$ for $q>1$, we get
\[
q^{2}-\frac{3}{4}+\left(2q-\frac{3}{4q}\right)\ln i>q^{2}-\frac{3}{4}+\frac{5}{4}\ln 3>q^{2}+\frac{1}{2}.
\]
Also, $\frac{4q}{3i}+\frac{5}{8}q\le \frac{4q}{9}+\frac{5}{8}q=\frac{77}{72}q$, and since $q^2+\frac{1}{2}>\frac{77}{72}q$ for all $q$, the lemma is proved.	
\end{proof}

\begin{lemma}\label{lem_pos_i1}
For $p>2$ and $\frac{1}{p}+\frac{1}{q}=1$, there exists a constant $c=c(p)>0$ such that for every natural number $n\ge 2$, the following inequality holds:
\begin{align}\label{eq11}
\frac{\ln^2 2+2q^2}{2^{1/q}}+\frac{2}{3}\frac{q}{2^{3/q}}-\ln^2 2-2q\sum_{k=2}^n\frac{1}{k^{1+2/q}}
-\frac{\ln^2 2-q\ln 2+\frac{3}{2}q^2}{q2^{1+2/q}}>c(p).
\end{align}
\end{lemma}	
\begin{proof}
Put
\[
F(x)=x\bigl(2^{1+1/x}-1\bigr),\qquad 1\leq x\leq2.
\]
Differentiation gives
\[
F'(x)=2^{1+1/x}\left(1-\frac{\ln2}{x}\right)-1,
\qquad
F''(x)=\frac{2^{1+1/x}(\ln2)^2}{x^3}>0.
\]
Since $F'(1)=3-4\ln2>0$, $F$ is increasing, and therefore
$F(q)>F(1)=3$ for $1<q\leq2$. Also, $x\mapsto x/2^{2/x}$ is increasing
on $[1,2]$, so $q/2^{2/q}\geq1/4$.

By comparison with an integral,
\[
\sum_{k=2}^{n}\frac1{k^{1+2/q}}
<\frac1{2^{1+2/q}}+\int_2^\infty\frac{dx}{x^{1+2/q}}
=\frac{1+q}{2\,2^{2/q}}.
\]
Furthermore, since $1<q\leq2$ and $(\ln2-q/2)^2<1/10$,
\[
\frac{\ln^22-q\ln2+\frac32q^2}{q2^{1+2/q}}
<\frac{1}{20q2^{2/q}}+\frac{5q}{2^{3+2/q}}.
\]
Using
\[
\frac23\frac{q}{2^{3/q}}>\frac{1}{20q2^{2/q}},
\qquad
(1-2^{-1/q})\ln^22<\frac14,
\]
we obtain, for the left-hand side $E_n$ of \eqref{eq11},
\[
\begin{aligned}
E_n
&>\frac{q}{2^{2/q}}\left[q\bigl(2^{1+1/q}-1\bigr)-\frac{13}{8}\right]
-(1-2^{-1/q})\ln^22\\
&>\frac14\left(3-\frac{13}{8}\right)-\frac14
=\frac{3}{32}.
\end{aligned}
\]
Thus \eqref{eq11} holds with the uniform choice $c(p)=3/32$.
\end{proof}

\begin{lemma}\label{lem_L2_i2}
For $p>2$, $\frac{1}{p}+\frac{1}{q}=1$, and any natural numbers $i$ and $n$ such that $2\le i\le n$, the following inequality holds:
\begin{align}\label{eq12}
\sum_{k=i}^{n}\frac{1}{k^p}&\left(k^{1/q}-\frac{1}{p} \right)^{p/q-1}
\left[k^{1/q}\left(\ln^2k-2q\ln k+2q^2\right)-2q^2\right]\notag\\
&>\frac{q\left(\ln^2i+2q^2 \right)}{i^{1/q}}-\frac{q\left(\ln^2n+2q^2 \right)}{n^{1/q}}
-2q^2\sum_{k=i}^{n}\frac{1}{k^{1+2/q}}\notag\\
&-\frac{\ln^2i-q\ln i+\frac{3}{2}q^2}{2i^{2/q}}+\frac{2q^2}{3i^{3/q}}-\frac{2q^2}{3n^{3/q}}.
\end{align}
\end{lemma}	
\begin{proof}
We write
\begin{align*}
\sum_{k=i}^{n}\frac{1}{k^p}&\left(k^{1/q}-\frac{1}{p} \right)^{p/q-1}
\left[k^{1/q}\left(\ln^2k-2q\ln k+2q^2\right)-2q^2\right]=J-I,
\end{align*}
where
\begin{align*}
J&=\sum_{k=i}^{n}\frac{1}{k^p}\left(k^{1/q} \right)^{p/q-1}
\left[k^{1/q}\left(\ln^2k-2q\ln k+2q^2\right)-2q^2\right]\\
&=\sum_{k=i}^{n}\frac{\ln^2k-2q\ln k+2q^2}{k^{1+1/q}}-2q^2\sum_{k=i}^{n}\frac{1}{k^{1+2/q}}
\end{align*}
and
\begin{align*}
I&=\sum_{k=i}^{n}\frac{1}{k^p}
\left[\left(k^{1/q}\right)^{p/q-1}-\left(k^{1/q}-\frac{1}{p}\right)^{p/q-1}\right]
\left[k^{1/q}\left(\ln^2k-2q\ln k+2q^2\right)-2q^2\right].
\end{align*}
From \eqref{eq6}, we have
\begin{align*}
J&>\frac{q\left(\ln^2i+2q^2 \right)}{i^{1/q}}
+\frac{\ln^2i-2q\ln i+2q^2}{2i^{1+1/q}}-\frac{q\left(\ln^2n+2q^2 \right)}{n^{1/q}}
-2q^2\sum_{k=i}^{n}\frac{1}{k^{1+2/q}},
\end{align*}
and from \eqref{eq9}, we have
\begin{align*}
I&<\frac{\ln^2i-2q\ln i+2q^2}{qi^{1+2/q}}+\frac{\ln^2i-q\ln i+\frac{3}{2}q^2}{2i^{2/q}}
-\frac{2q^2}{3i^{3/q}}+\frac{2q^2}{3n^{3/q}}.
\end{align*}
For $i\geq 2$, we have $qi^{1/q}\geq 2$ and consequently	
\begin{align*}
\frac{\ln^2i-2q\ln i+2q^2}{2i^{1+1/q}}\geq\frac{\ln^2i-2q\ln i+2q^2}{qi^{1+2/q}}.
\end{align*}
Combining the bounds for $J$ and $I$, the lemma is proved.	
\end{proof}

\begin{lemma}\label{lem_L2_small}
For $1<p\leq2$, $\frac{1}{p}+\frac{1}{q}=1$, and any natural numbers $i$ and $n$ such that $i\le n$, the following inequality holds:
\begin{align}\label{eq12s}
\sum_{k=i}^{n}\frac{1}{k^p}&\left(k^{1/q}-\frac{1}{p} \right)^{p/q-1}
\left[k^{1/q}\left(\ln^2k-2q\ln k+2q^2\right)-2q^2\right]\notag\\
&>\frac{q\left(\ln^2i+2q^2 \right)}{i^{1/q}}
+\frac{\ln^2i-2q\ln i+2q^2}{2i^{1+1/q}}-\frac{q\left(\ln^2n+2q^2 \right)}{n^{1/q}}
-2q^2\sum_{k=i}^{n}\frac{1}{k^{1+2/q}}.
\end{align}
\end{lemma}
\begin{proof}
The proof is analogous to that of \cite[Lemma~2.14]{IG23} (Lemma~\ref{lem_L2_i2}
above): since $p/q-1=p-2\leq0$, the term $I$ there is non-positive, so the
left-hand side is at least $J$, and \eqref{eq6} gives the bound for $J$.
\end{proof}

\begin{lemma}\label{lem_pos_small}
Let $1<p\leq2$ and $\frac{1}{p}+\frac{1}{q}=1$. For all natural numbers $i\le n$,
\begin{align}\label{eq10s}
E_n(i)&:=2q^2-\big(\ln^2(i+1)-\ln^2i\big)-2qi^{1/q}\sum_{k=i}^{n}\frac{1}{k^{1+2/q}}
+\frac{\ln^2i-2q\ln i+2q^2}{2qi}\notag\\
&\geq q^2-\frac{3q}{2}-\frac34\geq\frac14 .
\end{align}
\end{lemma}
\begin{proof}
First, $\delta_i=\ln^2(i+1)-\ln^2i=\ln(1+\frac1i)\ln(i(i+1))<\frac34$: for
$i=1,2,3$ we have $\delta_i<0.49$, $0.73$, $0.72$, and for $i\geq4$,
$\delta_i\leq\ln(i(i+1))/i\leq\ln20/4<\frac34$. Next,
$\sum_{k=i}^{n}k^{-1-2/q}\leq i^{-1-2/q}+\int_i^\infty x^{-1-2/q}\,dx
=i^{-1-2/q}+\frac q2i^{-2/q}$, so that
$2qi^{1/q}\sum_{k=i}^{n}k^{-1-2/q}\leq\frac{2q}i+q^2$. Finally,
$\ln^2i-2q\ln i+2q^2=(\ln i-q)^2+q^2\geq q^2$. Therefore
\[
E_n(i)\geq2q^2-\frac34-\frac{2q}{i}-q^2+\frac{q}{2i}=q^2-\frac34-\frac{3q}{2i}
\geq q^2-\frac{3q}2-\frac34 ,
\]
and the last expression is at least $\frac14$ for $q\geq2$, that is, for $p\leq2$.
\end{proof}

\begin{lemma}\label{lem_series_asymp}
Let $p>1$, $\frac{1}{p}+\frac{1}{q}=1$, and $A>4$. Then for any natural numbers $i$ and $n$ such that $i\le n$, the following asymptotic relation holds:
\begin{align}\label{eq15.1}
&\sum_{j=2}^\infty (-1)^j \binom{p/q}{j}\frac{1}{A^j\ln^{2j}(n+1)}
\sum_{k=i}^n \frac{\ln^{2j}k-2qj\ln^{2j-1}k}{k^{1+1/q}}\notag\\
&=\frac{q}{i^{1/q}}\sum_{j=2}^\infty (-1)^j \binom{p/q}{j}\frac{\ln^{2j}i}{A^j\ln^{2j}(n+1)}
+O\left(\frac{1}{A^2\ln^{2}(n+1)i^{1/q}} \right)+O\left(\frac{1}{A^2n^{1/q}} \right).
\end{align}
\end{lemma}	
\begin{proof}
This is \cite[Lemma~2.16]{IG23}, stated there for $p\geq2$; the proof is
the same for every $p>1$.
\end{proof}

\section{Proof of the lower estimate}
Let $p>1$ and $n\geq2$. On $[1,n+1]$ we have
$\alpha\ln x\in[0,\alpha\ln(n+1)]\subset[0,\pi)$, and the function
$h(x)=\alpha q\cos(\alpha\ln x)+\sin(\alpha\ln x)$ is positive for
$\alpha\ln x\leq\pi/2$ and strictly decreasing for $\alpha\ln x>\pi/2$, with
$h(n+1)=0$. Hence $f^*\geq0$ on $[1,n+1]$, and $a_k^*>0$ for $1\leq k\leq n$.

The function $f^*$ in \eqref{eq20} is the almost extremal function of
\cite[Theorem~1.2(iv)]{IGint} on the interval $[a,b]=[1,n+1]$, for which
$L=\ln(n+1)$. That theorem holds for every $L>0$ and every $p>1$ and gives
\[
\frac{\int_1^{n+1}\big(\frac1x\int_1^xf^*(t)\,dt\big)^pdx}{\int_1^{n+1}(f^*(x))^p\,dx}
\geq q^p\left(1-\frac{c(p)}{\ln^2(n+1)}\right).
\]
By Lemma~\ref{lem:comparison}, the Hardy quotient of $(a_k^*)$ is at least
the left-hand side. Since $\ln(n+1)>\ln n$, this proves \eqref{eqR1} with
$c_1(p)=q^pc(p)$, and therefore also the lower estimate in \eqref{MR2}, for every $n\geq2$.
\qed

\begin{remark}
In \cite[Section~5]{IG23}, \eqref{eqR1} was proved for $p\geq2$ by a
direct discrete argument applied to the quantities
$M_i=a_i^{-p/q}\sum_{k\ge i}k^{-p}(a_1+\dots+a_k)^{p/q}$.
Lemma~\ref{lem:comparison} reduces the discrete estimate to the continuous
one, which shortens the proof and extends it to every $p>1$.
\end{remark}

\section{Proof of the upper estimate}
From H\"older's inequality, we have for any two sequences $\mu_i>0$ and $\eta_i\geq 0$, $i=1,\dots,n$,
\[
\sum _{i=1}^{k}\mu _{i}\eta _{i}\le \left(\sum _{i=1}^{k}\eta _{i}^{p}\right)^{1/p}\left(\sum _{i=1}^{k}\mu _{i}^{q}\right)^{1/q},
\]
or equivalently,
\[
\left(\frac{1}{k}\sum _{i=1}^{k}\mu _{i}\eta _{i}\right)^{p}\le \frac{1}{k^{p}}\left(\sum _{i=1}^{k}\eta _{i}^{p}\right)\left(\sum _{i=1}^{k}\mu _{i}^{q}\right)^{p/q}.
\]
Setting $a_i=\mu_i\eta_i$ and changing the order of summation, we get
\[
\sum _{k=1}^{n}\left(\frac{1}{k}\sum _{i=1}^{k}a_{i}\right)^{p}\le \sum _{i=1}^{n}M_{i}a_{i}^{p}\le \left(\max _{1\le i\le n}M_{i}\right)\sum _{i=1}^{n}a_{i}^{p},
\]
where
\[
M_{i}=\frac{1}{\mu _{i}^{p}}M_{i}^{*},\quad M_{i}^{*}=\sum _{k=i}^{n}\frac{1}{k^{p}}\left(\sum _{j=1}^{k}\mu _{j}^{q}\right)^{p/q}.
\]
Clearly,
\(d_{n}\le \max _{1\le i\le n}M_{i},\)
so we aim to choose a sequence $\mu=\{\mu_i\}_{i=1}^n$ with $\mu_i>0$ that makes
\(\min _{\mu >0}\,\max _{1\le i\le n}M_{i}\)
as small as possible.
\begin{remark}
By choosing, for instance,
\(\mu _{k}=k^{-1/(pq)},\quad k=1,2,\dots ,n,\)
we obtain Hardy's inequality with $d_n \le \left(\frac{p}{p-1} \right)^p$. Indeed,
\begin{equation}\label{eq14}
\sum_{j=1}^{k}\mu_j^q=1+\sum_{j=2}^{k}\frac{1}{j^{1/p}}<1+\int_1^k\frac{dx}{x^{1/p}}=qk^{1/q}-q+1=
qk^{1/q}\left(1-\frac{1}{pk^{1/q}} \right),
\end{equation}
and from \eqref{eq5} of Lemma \ref{lem_telescope} (for $p>2$) or \eqref{eq5s} of Lemma~\ref{lem_telescope_small} (for $1<p\leq2$),
\[
M_{i}^{*}\le q^{p/q}\sum _{k=i}^{n}\frac{1}{k^{1+1/q}}\left(1-\frac{1}{pk^{1/q}}\right)^{p/q}\le \left(\frac{p}{p-1}\right)^{p}i^{-1/q}.
\]
Consequently,
\(M_{i}\le \left(\frac{p}{p-1}\right)^{p}\quad \text{and}\quad d_{n}\le \left(\frac{p}{p-1}\right)^{p}.\)
Moreover, since the inequality in \eqref{eq14} is strict for $k\ge 2$ (and $M_n < (p/(p-1))^p$), it follows that $d_n < \left(\frac{p}{p-1}\right)^p$ for every $n\ge 2$.
\end{remark}
In order to prove \eqref{MR2}, we make a more refined choice of the sequence $\mu_k$. Motivated by the Taylor expansion $\cos(\alpha \ln x) \approx 1 - \frac{1}{2}\alpha^2 \ln^2 x$ of the near-extremal weight from Theorem \ref{th02} for $\alpha \asymp (\ln(n+1))^{-1}$, we perturb the classical scale-invariant weight $x^{-1/p}$ by a quadratic logarithmic term and set
\[
\mu _{k}=\left(\frac{A}{k^{1/p}}-\frac{1}{\ln ^{2}(n+1)}\int _{k}^{k+1}\frac{\ln ^{2}x}{x^{1/p}}dx\right)^{1/q},\quad k=1,\dots ,n,
\]
where $A=A(p)$ is a sufficiently large constant depending only on $p$ to be specified below; in particular, we take $A>4$. Since $A>4$ and $\ln^2 x \le \ln^2(n+1)$ on $[1, n+1]$, the sequence $\{\mu_k\}_{k=1}^n$ is well defined and strictly positive. For every $1\le i\le n$, we have
\begin{equation}\label{eq31a}
\mu_i^p<\frac{A^{p/q}}{i^{1/q}}=\frac{c(p)}{i^{1/q}},
\end{equation}
and since $\frac{\ln^2(i+1)}{A\ln^2(n+1)} \le \frac{1}{A} < \frac{1}{2}$, the binomial series converges uniformly and yields
\begin{align}\label{eq15}
\mu_i^p&>\left(\frac{A}{i^{1/p}}-\frac{\ln^2(i+1)}{i^{1/p}\ln^2(n+1)}\right)^{p/q}
=\frac{A^{p/q}}{i^{1/q}}\left(1-\frac{\ln^2(i+1)}{A\ln^2(n+1)}\right)^{p/q}\notag\\
&=\frac{A^{p/q}}{i^{1/q}}\sum_{j=0}^{\infty}(-1)^j \binom{p/q}{j}
\left(\frac{\ln^2(i+1)}{A\ln^2(n+1)} \right)^j.
\end{align}
Next,
\begin{align*}
\sum_{j=1}^{k}\mu_j^q
&=A\sum_{j=1}^{k}\frac{1}{j^{1/p}}-\frac{1}{\ln^2(n+1)}\int_{1}^{k+1}\frac{\ln^2 x}{x^{1/p}}dx\\
&<A\sum_{j=1}^{k}\frac{1}{j^{1/p}}-\frac{1}{\ln^2(n+1)}\int_{1}^{k}\frac{\ln^2 x}{x^{1/p}}dx.
\end{align*}
Since
\(\int _{1}^{k}\frac{\ln ^{2}x}{x^{1/p}}dx=qk^{1/q}\left(\ln ^{2}k-2q\ln k+2q^{2}\right)-2q^{3},\)
using \eqref{eq14} we obtain
\begin{align*}
\sum_{j=1}^{k}\mu_j^q
&<Aq\left(k^{1/q}-\frac{1}{p} \right)-\frac{q}{\ln^2(n+1)}\left[k^{1/q}\left(\ln^2k-2q\ln k+2q^2 \right)-2q^2 \right]\\
&=Aq\left(k^{1/q}-\frac{1}{p} \right)(1-S(k)),
\end{align*}
where we denote
\(S(k)=\frac{k^{1/q}\left(\ln ^{2}k-2q\ln k+2q^{2}\right)-2q^{2}}{A\left(k^{1/q}-\frac{1}{p}\right)\ln ^{2}(n+1)}.\)
Note that $S(1)=0$ and for $2\le k\le n$ and $A>2$ sufficiently large (depending only on $p$), $0 < S(k) < \frac{1}{2}$, so $(1-S(k))^{p/q}$ can be expanded into an absolutely convergent binomial series. Thus,
\begin{align}
(Aq)^{-p/q}M_i^*&<(Aq)^{-p/q}\sum_{k=i}^{n} \frac{1}{k^p}\left[Aq\left(k^{1/q}-\frac{1}{p} \right)\right]^{p/q}
\left(1-S(k)\right)^{p/q}\notag\\
&=\sum_{k=i}^n \frac{1}{k^p}\left(k^{1/q}-\frac{1}{p} \right)^{p/q}
\sum_{j=0}^\infty (-1)^j \binom{p/q}{j}S^j(k) \notag\\
&=\sum_{k=i}^n \frac{1}{k^p}\left(k^{1/q}-\frac{1}{p} \right)^{p/q}
-\frac{p}{q}\sum_{k=i}^n \frac{1}{k^p}\left(k^{1/q}-\frac{1}{p} \right)^{p/q}S(k) \notag\\
&\quad+\sum_{k=i}^n \frac{1}{k^p}\left(k^{1/q}-\frac{1}{p} \right)^{p/q}
\sum_{j=2}^\infty (-1)^j \binom{p/q}{j}S^j(k)=L_1-L_2+L_3.
\end{align}
We first estimate $L_1$ and $L_2$ for $p>2$; the case $1<p\leq2$ is treated
in Subsection~\ref{sub:small-p}. The estimates \eqref{eq30} and
\eqref{eq31} for $L_3$ below hold for every $p>1$.

From \eqref{eq5} of Lemma \ref{lem_telescope},
\begin{equation}\label{L1}
L_1=\sum_{k=i}^n \frac{1}{k^p}\left(k^{1/q}-\frac{1}{p} \right)^{p/q}
\le q\left(\frac{1}{i^{1/q}}- \frac{1}{(n+1)^{1/q}}\right).
\end{equation}
From \eqref{eq12} of Lemma \ref{lem_L2_i2}, we have for $2\le i\le n$,
\begin{align}\label{L21}
L_2(i\geq 2)
&=\frac{p}{q}\sum_{k=i}^n \frac{1}{k^p}\left(k^{1/q}-\frac{1}{p} \right)^{p/q}S(k)\notag\\
&>\frac{p}{qA\ln^2(n+1)}
\Bigg[\frac{q\left(\ln^2i+2q^2 \right)}{i^{1/q}}-\frac{q\left(\ln^2n+2q^2 \right)}{n^{1/q}}
-2q^2\sum_{k=i}^{n}\frac{1}{k^{1+2/q}}\notag\\
&\quad-\frac{\ln^2i-q\ln i+\frac{3}{2}q^2}{2i^{2/q}}+\frac{2q^2}{3i^{3/q}}-\frac{2q^2}{3n^{3/q}}\Bigg],
\end{align}
and since $S(1)=0$, the sum for $i=1$ equals the sum over $2\le k\le n$, so Lemma~\ref{lem_L2_i2} with $i=2$ yields
\begin{align}\label{L22}
L_2(i=1)
&=\frac{p}{q}\sum_{k=1}^n \frac{1}{k^p}\left(k^{1/q}-\frac{1}{p} \right)^{p/q}S(k)\notag\\
&>\frac{p}{qA\ln^2(n+1)}
\Big[\frac{q\left(\ln^2 2+2q^2 \right)}{2^{1/q}}-\frac{q\left(\ln^2n+2q^2 \right)}{n^{1/q}}
-2q^2\sum_{k=2}^{n}\frac{1}{k^{1+2/q}}\notag\\
&\quad-\frac{\ln^2 2-q\ln 2+\frac{3}{2}q^2}{2^{1+2/q}}+\frac{2}{3}\frac{q^2}{2^{3/q}}-\frac{2q^2}{3n^{3/q}}\Big].
\end{align}
Put $N=\ln(n+1)$. For $k\geq2$, write
\[
S(k)=\frac{k^{1/q}\ln^2k}{A\left(k^{1/q}-\frac1p\right)N^2}R_k,
\qquad
R_k=1-\frac{2q}{\ln k}
+\frac{2q^2(1-k^{-1/q})}{\ln^2k}.
\]
Since $k\geq2$, there is a constant $C(p)$ such that
\[
R_k=1-\frac{2q}{\ln k}+O\left(\frac{C(p)}{\ln^2k}\right),
\qquad
|R_k-1|\leq\frac{C(p)}{\ln k}.
\]
Taylor's formula, with its remainder estimated uniformly for all integers
$j\geq2$ and $k\geq2$, therefore gives
\[
R_k^j=1-\frac{2qj}{\ln k}
+O\left(\frac{C(p)^j j^2}{\ln^2k}\right).
\]
Consequently,
\begin{align*}
S^j(k)
&=\left[\frac{k^{1/q}}{A\left(k^{1/q}-\frac1p\right)N^2}\right]^j
\left[\ln^{2j}k-2qj\ln^{2j-1}k\right]\\
&\quad+\left(\frac{C(p)}{A}\right)^j
O\left(\frac{j^2}{N^2}\right),
\qquad j\geq2.
\end{align*}
It follows that $L_3=L_{31}+L_{32}$, where
\begin{align*}
L_{31}
&=\sum_{k=i}^n\frac{1}{k^p}\left(k^{1/q}-\frac1p\right)^{p/q}
\sum_{j=2}^\infty(-1)^j\binom{p/q}{j}
\frac{k^{j/q}\left(\ln^{2j}k-2qj\ln^{2j-1}k\right)}
{A^j\left(k^{1/q}-\frac1p\right)^jN^{2j}},\\
L_{32}
&=\sum_{k=i}^n\frac{1}{k^p}\left(k^{1/q}-\frac1p\right)^{p/q}
\sum_{j=2}^\infty(-1)^j\binom{p/q}{j}
\left(\frac{C(p)}{A}\right)^jO\left(\frac{j^2}{N^2}\right).
\end{align*}
Choose $A=A(p)$ so large that $A>2C(p)$. Since
\[
\frac{1}{k^p}\left(k^{1/q}-\frac1p\right)^{p/q}
\leq\frac{1}{k^{1+1/q}},
\qquad
\sum_{k=i}^n\frac1{k^{1+1/q}}
\leq(1+q)i^{-1/q},
\]
absolute convergence of the geometric majorant gives
\[
|L_{32}|
\leq\frac{C(p)}{A^2N^2i^{1/q}}.
\]
For $L_{31}$, use the identity
\[
\frac{1}{k^p}\left(k^{1/q}-\frac1p\right)^{p/q}
\left(\frac{k^{1/q}}{k^{1/q}-1/p}\right)^j
=\frac{1}{k^{1+1/q}}
\left(1-\frac{1}{pk^{1/q}}\right)^{p/q-j}.
\]
Since $k\geq2$ and $j\geq2$, the last factor satisfies
\[
\left(1-\frac{1}{pk^{1/q}}\right)^{p/q-j}
=1+O\left(\frac{C(p)^j j}{k^{1/q}}\right)
=1+O\left(\frac{C(p)^j j}{\ln^2k}\right),
\]
uniformly in $k$ and $j$. Summing this error with $A=A(p)$ sufficiently
large gives
\[
L_{31}
=\sum_{j=2}^\infty(-1)^j\binom{p/q}{j}\frac1{A^jN^{2j}}
\sum_{k=i}^n\frac{\ln^{2j}k-2qj\ln^{2j-1}k}{k^{1+1/q}}
+\frac1{i^{1/q}}O\left(\frac1{A^2N^2}\right).
\]
Applying Lemma~\ref{lem_series_asymp} to the double sum and adding the
bound for $L_{32}$, we obtain
\begin{align}\label{eq30}
L_3(i\geq2)
&=\frac{q}{i^{1/q}}\sum_{j=2}^\infty(-1)^j\binom{p/q}{j}
\frac{\ln^{2j}i}{A^j\ln^{2j}(n+1)}\notag\\
&\quad+\frac1{i^{1/q}}O\left(\frac1{A^2\ln^2(n+1)}\right)
+O\left(\frac1{A^2n^{1/q}}\right).
\end{align}
Since \(S(1)=0\), we have for \(i=1\),
\begin{align}\label{eq31} L_{3}(i=1)&=\sum_{k=1}^n \frac{1}{k^p}\left(k^{1/q}-\frac{1}{p} \right)^{p/q} \sum_{j=2}^\infty (-1)^j \binom{p/q}{j}S^j(k)\notag\\ &=\sum_{k=2}^n \frac{1}{k^p}\left(k^{1/q}-\frac{1}{p} \right)^{p/q} \sum_{j=2}^\infty (-1)^j \binom{p/q}{j}S^j(k)\notag\\ &=\frac{q}{2^{1/q}}\sum_{j=2}^\infty (-1)^j \binom{p/q}{j}\frac{\ln^{2j} 2}{A^j\ln^{2j}(n+1)}\notag\\ &\quad+O\left(\frac{1}{A^2\ln^2(n+1)}\right)+O\left(\frac{1}{A^2 n^{1/q}}\right)\notag\\ &=\frac{q}{2^{1/q}}\sum_{j=2}^\infty (-1)^j \binom{p/q}{j}\frac{\ln^{2j} 2}{A^j\ln^{2j}(n+1)} +O\left(\frac{1}{A^2\ln^2(n+1)}\right). \end{align}
\subsection{Conclusion for $p>2$}
Let $p>2$. We estimate \(M_{i}\) by considering the cases \(i=1\) and \(i\geq 2\) separately.
(\textbf{Case \(i=1\).})
Denote by $\mathcal{E}_n$ the left-hand side of \eqref{eq11}. The bracket in
\eqref{L22}, divided by $q$, equals $\mathcal{E}_n+\ln^22$ plus the terms
containing $n$. Hence \eqref{L1}, \eqref{L22} and \eqref{eq31} give
\begin{align*}
(Aq)^{-p/q}M_{1}^{*}
&<q-\frac{p\ln^22}{A\ln^2(n+1)}-\frac{p\,\mathcal{E}_n}{A\ln^2(n+1)}\\
&\quad+\frac{q}{2^{1/q}}\sum_{j=2}^{\infty}(-1)^{j}\binom{p/q}{j}\frac{\ln^{2j}2}{A^{j}\ln^{2j}(n+1)}\\
&\quad+O\left(\frac{1}{A^{2}\ln^{2}(n+1)}\right)-T_{1}\\
&=q\sum_{j=0}^{\infty}(-1)^{j}\binom{p/q}{j}\frac{\ln^{2j}2}{A^{j}\ln^{2j}(n+1)}\\
&\quad-q\Big(1-\frac{1}{2^{1/q}}\Big)\sum_{j=2}^{\infty}(-1)^{j}\binom{p/q}{j}\frac{\ln^{2j}2}{A^{j}\ln^{2j}(n+1)}\\
&\quad-\frac{p\,\mathcal{E}_n}{A\ln^2(n+1)}+O\left(\frac{1}{A^{2}\ln^{2}(n+1)}\right)-T_{1}\\
&=q\sum_{j=0}^{\infty}(-1)^{j}\binom{p/q}{j}\frac{\ln^{2j}2}{A^{j}\ln^{2j}(n+1)}
-\frac{p\,\mathcal{E}_n}{A\ln^2(n+1)}\\
&\quad+O\left(\frac{1}{A^{2}\ln^{2}(n+1)}\right)-T_{1},
\end{align*}
where
\[
T_{1}=\frac{q}{(n+1)^{1/q}}-\frac{p}{A\ln ^{2}(n+1)}\left[\frac{\ln ^{2}n+2q^{2}}{n^{1/q}}+\frac{2q}{3n^{3/q}}\right].
\]
Since \(\frac{\ln ^{2}n+2q^{2}}{\ln ^{2}(n+1)}\) is bounded for all \(n\geq 2\), by choosing \(A=A(p)\) sufficiently large we have \(T_1 > 0\) for all \(n\geq 2\). By Lemma~\ref{lem_pos_i1}, $\mathcal{E}_n>b_1:=3/32$. Taking \(A=A(p)\) so large that the error term \(O(A^{-2}\ln^{-2}(n+1))\) is at most \(pb_1/(2A\ln^2(n+1))\), we obtain
\[
(Aq)^{-p/q}M_{1}^{*}<q\sum _{j=0}^{\infty }(-1)^{j}\binom{p/q}{j}\frac{\ln ^{2j}2}{A^{j}\ln ^{2j}(n+1)}-\frac{b_{2}(p)}{A\ln ^{2}(n+1)},
\qquad b_2(p)=\frac{pb_1}{2}.
\]
Dividing by \(\mu _{1}^{p}\) and using \eqref{eq31a} and \eqref{eq15} for \(i=1\), we get
\(M_{1}<\left(\frac{p}{p-1}\right)^{p}-\frac{c_{3}(p)}{\ln ^{2}(n+1)}.\)
(\textbf{Case \(i\geq 2\).})
From \eqref{L1}, \eqref{L21}, and \eqref{eq30}, we obtain
\begin{align*} &(Aq)^{-p/q}M_i^* <q\left[\frac{1}{i^{1/q}}-\frac{1}{(n+1)^{1/q}}\right]\\ &\quad-\frac{p}{qA\ln^2(n+1)} \Big[\frac{q\left(\ln^2i+2q^2 \right)}{i^{1/q}}-\frac{q\left(\ln^2n+2q^2 \right)}{n^{1/q}} -2q^2\sum_{k=i}^{n}\frac{1}{k^{1+2/q}}\notag\\ &\quad-\frac{\ln^2i-q\ln i+\frac{3}{2}q^2}{2i^{2/q}}+\frac{2q^2}{3i^{3/q}}-\frac{2q^2}{3n^{3/q}}\Big] +O\left(\frac{1}{A^2n^{1/q}} \right)\\ &\quad+\frac{q}{i^{1/q}}\sum_{j=2}^\infty (-1)^j \binom{p/q}{j}\frac{\ln^{2j}i}{A^j\ln^{2j}(n+1)} +\frac{1}{i^{1/q}}O\left(\frac{1}{A^2\ln^2(n+1)}\right)\\ &=\frac{q}{i^{1/q}}\sum_{j=0}^\infty (-1)^j \binom{p/q}{j}\frac{\ln^{2j}i}{A^j\ln^{2j}(n+1)} -\frac{q}{(n+1)^{1/q}}\\ &\quad-\frac{p}{A\ln^2(n+1)} \Big[\frac{2q^2}{i^{1/q}}-\frac{\ln^2n+2q^2}{n^{1/q}} -2q\sum_{k=i}^{n}\frac{1}{k^{1+2/q}}+\frac{2q}{3i^{3/q}}-\frac{2q}{3n^{3/q}}\notag\\ &\quad-\frac{\ln^2i-q\ln i+\frac{3}{2}q^2}{2qi^{2/q}}\Big] +\frac{1}{i^{1/q}}O\left(\frac{1}{A^2\ln^2(n+1)}\right)+O\left(\frac{1}{A^2n^{1/q}} \right)\\ &=\frac{q}{i^{1/q}}\sum_{j=0}^\infty (-1)^j \binom{p/q}{j}\frac{\ln^{2j}(i+1)}{A^j\ln^{2j}(n+1)} -\frac{q}{i^{1/q}}\sum_{j=2}^\infty (-1)^j \binom{p/q}{j}\frac{\ln^{2j}(i+1)-\ln^{2j}i}{A^j\ln^{2j}(n+1)}\notag\\ &\quad-\frac{p}{A\ln^2(n+1)} \Big[\frac{2q^2-\ln^2(i+1)+\ln^2i}{i^{1/q}} -2q\sum_{k=i}^{n}\frac{1}{k^{1+2/q}}\notag\\ &\quad-\frac{\ln^2i-q\ln i+\frac{3}{2}q^2}{2qi^{2/q}}+\frac{2q}{3i^{3/q}}\Big]+ \frac{1}{i^{1/q}}O\left(\frac{1}{A^2\ln^2(n+1)}\right)-T_2, \end{align*}
where
\[
T_{2}=\frac{q}{(n+1)^{1/q}}-\frac{p}{A\ln ^{2}(n+1)}\left[\frac{\ln ^{2}n+2q^{2}}{n^{1/q}}+\frac{2q}{3n^{3/q}}\right]+O\left(\frac{1}{A^{2}n^{1/q}}\right).
\]
Again, by taking \(A=A(p)\) sufficiently large, we ensure \(T_2>0\) for all \(n\geq 2\). Moreover,
\begin{align*}
\left|{}\frac{q}{i^{1/q}}\sum _{j=2}^{\infty }(-1)^{j}\binom{p/q}{j}\frac{\ln ^{2j}(i+1)-\ln ^{2j}i}{A^{j}\ln ^{2j}(n+1)}\right|{}=\frac{1}{i^{1/q}}O\left(\frac{1}{A^{2}\ln ^{2}(n+1)}\right).
\end{align*}
Using \(\ln^2(i+1)-\ln^2 i<\frac{3}{4}\) for \(i\ge 2\) and
\[
\sum _{k=i}^{n}\frac{1}{k^{1+2/q}}\le \frac{1}{i^{1+2/q}}+\int _{i}^{n}\frac{dx}{x^{1+2/q}}<\frac{1}{i^{1+2/q}}+\frac{q}{2i^{2/q}},
\]
we obtain
\begin{align*}
&\frac{2q^{2}-\ln ^{2}(i+1)+\ln ^{2}i}{i^{1/q}}-2q\sum _{k=i}^{n}\frac{1}{k^{1+2/q}}-\frac{\ln ^{2}i-q\ln i+\frac{3}{2}q^{2}}{2qi^{2/q}}+\frac{2q}{3i^{3/q}}\\ &>\frac{1}{i^{1/q}}\left[2q^{2}-\frac{3}{4}+\frac{2q}{3i^{2/q}}-\frac{2q}{i^{1+1/q}}-\frac{q^{2}}{i^{1/q}}-\frac{\ln ^{2}i-q\ln i+\frac{3}{2}q^{2}}{2qi^{1/q}}\right].
\end{align*}
By Lemma \ref{lem_pos_i2}, there is a constant \(c_4(p)>0\) such that
\begin{align*}
\frac{2q^{2}-\ln ^{2}(i+1)+\ln ^{2}i}{i^{1/q}}-2q\sum _{k=i}^{n}\frac{1}{k^{1+2/q}}-\frac{\ln ^{2}i-q\ln i+\frac{3}{2}q^{2}}{2qi^{2/q}}+\frac{2q}{3i^{3/q}}>\frac{c_{4}(p)}{i^{1/q}}.
\end{align*}
Hence,
\begin{align*}
&(Aq)^{-p/q}M_{i}^{*}\\ 
&<\frac{q}{i^{1/q}}\sum _{j=0}^{\infty }(-1)^{j}\binom{p/q}{j}\frac{\ln ^{2j}(i+1)}{A^{j}\ln ^{2j}(n+1)}\\
&\quad-\frac{pc_{4}(p)}{A\ln ^{2}(n+1)i^{1/q}}+\frac{1}{i^{1/q}}O\left(\frac{1}{A^{2}\ln ^{2}(n+1)}\right).
\end{align*}
Choosing \(A=A(p)\) sufficiently large, we obtain
\[
M_{i}^{*}<\frac{A^{p/q}q^{p}}{i^{1/q}}\sum _{j=0}^{\infty }(-1)^{j}\binom{p/q}{j}\frac{\ln ^{2j}(i+1)}{A^{j}\ln ^{2j}(n+1)}-\frac{c_{5}(p)}{i^{1/q}\ln ^{2}(n+1)}.
\]
Dividing by \(\mu _{i}^{p}\) and applying \eqref{eq31a} and \eqref{eq15}, we deduce that
\[
M_{i}<q^{p}-\frac{c_{6}(p)}{\ln ^{2}(n+1)}=\left(\frac{p}{p-1}\right)^{p}-\frac{c_{6}(p)}{\ln ^{2}(n+1)}.
\]
Note that all threshold requirements on \(A\) (namely \(A>\max\{4,2C(p)\}\), \(0 < S(k) < 1/2\), \(T_1 > 0\), \(T_2 > 0\), and the domination of the \(O(A^{-2})\) error terms) depend solely on \(p\) and hold uniformly for all \(n \ge 2\) and \(1 \le i \le n\); thus, a single finite choice of \(A=A(p)\) satisfies every condition simultaneously. Combining the estimates for \(i=1\) and \(2\le i\le n\), and noting that \(\ln(n+1) \le 2\ln n\) for every \(n\ge 2\), we conclude that
\[
d_{n}\le \max _{1\le i\le n}M_{i}<\left(\frac{p}{p-1}\right)^{p}-\frac{c_2(p)}{\ln ^{2}n}
\]
for every natural number \(n\ge 2\), where we may take \(c_2(p)=\frac{1}{4}\min\{c_3(p),c_6(p)\}>0\). This proves the upper estimate in \eqref{MR2} for $p>2$.

\subsection{The case $1<p\leq2$}\label{sub:small-p}
Let $1<p\leq2$, so that $q\geq2$ and $0<p/q\leq1$. The choice of $\mu_k$,
the bounds \eqref{eq31a} and \eqref{eq15}, the decomposition
$(Aq)^{-p/q}M_i^*<L_1-L_2+L_3$ and the estimates \eqref{eq30} and
\eqref{eq31} for $L_3$ were obtained without using $p>2$. In \eqref{eq31}
the main term is $O\big(A^{-2}\ln^{-4}(n+1)\big)$, and $\ln1=0$;
hence, for every $1\leq i\leq n$,
\begin{equation}\label{eq30s}
L_3=\frac{q}{i^{1/q}}\sum_{j=2}^\infty(-1)^j\binom{p/q}{j}
\frac{\ln^{2j}i}{A^j\ln^{2j}(n+1)}
+\frac1{i^{1/q}}O\left(\frac1{A^2\ln^2(n+1)}\right)
+O\left(\frac1{A^2n^{1/q}}\right).
\end{equation}
By Lemma~\ref{lem_telescope_small},
\[
L_1\leq\frac{q}{i^{1/q}}-\frac{q^{2-p}}{(n+1)^{1/q}},
\]
and by Lemma~\ref{lem_L2_small}, since
$S(k)=\big[k^{1/q}(\ln^2k-2q\ln k+2q^2)-2q^2\big]/\big(A(k^{1/q}-\frac1p)\ln^2(n+1)\big)$,
\begin{align*}
L_2>\frac{p}{qA\ln^2(n+1)}\Big[&\frac{q(\ln^2i+2q^2)}{i^{1/q}}
+\frac{\ln^2i-2q\ln i+2q^2}{2i^{1+1/q}}\\
&-\frac{q(\ln^2n+2q^2)}{n^{1/q}}-2q^2\sum_{k=i}^n\frac1{k^{1+2/q}}\Big].
\end{align*}
Put
\[
x_i=\frac{\ln^2(i+1)}{A\ln^2(n+1)}\leq\frac1A .
\]
Since $\binom{p/q}{1}=p/q$, the term
$-p\ln^2i\big/\big(A\ln^2(n+1)\,i^{1/q}\big)$ of $-L_2$ is the term $j=1$
of the series in \eqref{eq30s}. We replace $\ln^2i$ by $\ln^2(i+1)$ in the terms
$j\geq1$. For $j=1$ this changes the expression by
$p\delta_i/(A\ln^2(n+1)i^{1/q})$, where $\delta_i=\ln^2(i+1)-\ln^2i$; for
$j\geq2$, since $a^j-b^j\leq ja^{j-1}(a-b)$ for $a\geq b\geq0$ and
$\delta_i<\frac34$, the change is
$i^{-1/q}O\big(A^{-2}\ln^{-2}(n+1)\big)$. Collecting terms and using
$\sum_{j\geq0}(-1)^j\binom{p/q}{j}x_i^j=(1-x_i)^{p/q}$, we obtain
\[
(Aq)^{-p/q}M_i^*<\frac{q}{i^{1/q}}(1-x_i)^{p/q}
-\frac{p\,E_n(i)}{A\ln^2(n+1)\,i^{1/q}}
+\frac1{i^{1/q}}O\left(\frac1{A^2\ln^2(n+1)}\right)-T_3,
\]
with $E_n(i)$ as in \eqref{eq10s} and
\[
T_3=\frac{q^{2-p}}{(n+1)^{1/q}}
-\frac{p(\ln^2n+2q^2)}{A\ln^2(n+1)\,n^{1/q}}
+O\left(\frac1{A^2n^{1/q}}\right).
\]
By Lemma~\ref{lem_pos_small}, $E_n(i)\geq\kappa(p):=q^2-\frac{3q}2-\frac34>0$.
Since $(\ln^2n+2q^2)/\ln^2(n+1)$ and $((n+1)/n)^{1/q}$ are bounded for
$n\geq2$, we can choose $A=A(p)$ so large that $T_3>0$ and the
$O(A^{-2})$ term does not exceed $p\kappa(p)/(2A\ln^2(n+1)i^{1/q})$, for all
$n\geq2$ and $1\leq i\leq n$. Then
\[
(Aq)^{-p/q}M_i^*<\frac{q}{i^{1/q}}\left[(1-x_i)^{p/q}
-\frac{p\kappa(p)}{2qA\ln^2(n+1)}\right].
\]
Dividing by \(\mu_i^p\) and using \eqref{eq15}, $(1-x_i)^{p/q}\leq1$ and
$q^{p/q+1}=q^p$, we get
\[
M_i<q^p\left(1-\frac{p\kappa(p)}{2qA\ln^2(n+1)}\right),
\qquad1\leq i\leq n .
\]
Since $\ln(n+1)\leq2\ln n$ for $n\geq2$, it follows that
$d_n\leq\max_iM_i<q^p-c_2(p)/\ln^2n$ with
$c_2(p)=p\,\kappa(p)\,q^{p-1}/(8A)$. This proves the upper estimate in \eqref{MR2}
for $1<p\leq2$ and completes the proof of Theorem~\ref{th2}.

\bibliographystyle{amsplain}

\end{document}